\documentclass[11pt,a4paper]{amsart}
\usepackage[T1]{fontenc}
\usepackage{lmodern}
\usepackage{amsmath,amssymb,mathtools}
\usepackage[margin=25mm]{geometry}
\usepackage{microtype}
\usepackage{xcolor}
\usepackage[colorlinks=true,linkcolor=blue!45!black,citecolor=blue!45!black,urlcolor=blue!45!black]{hyperref}
\hypersetup{pdftitle={A coefficient-sum identity for Grothendieck polynomials},pdfsubject={Partial specializations, equality cases, cumulative coefficients, and the double extension},pdfauthor={Xuanying Han; Shunli Ma; Sophie C. C. Sun}}
\newtheorem{theorem}{Theorem}[section]
\newtheorem{lemma}[theorem]{Lemma}
\newtheorem{proposition}[theorem]{Proposition}
\newtheorem{corollary}[theorem]{Corollary}
\theoremstyle{definition}
\newtheorem{example}[theorem]{Example}
\theoremstyle{remark}

\numberwithin{equation}{section}
\DeclareMathOperator{\supp}{supp}
\DeclareMathOperator{\raj}{raj}
\newcommand{\G}{\mathfrak G}
\newcommand{\Z}{\mathbb Z}

\newcommand{\Q}{\mathbb Q}
\newcommand{\one}{\mathbf 1}
\newcommand{\zero}{\mathbf 0}
\newcommand{\bpartial}{\overline\partial}
\newcommand{\hpartial}{\widehat\partial}
\newcommand{\topdeg}{\mathrm{top}}
\newcommand{\PD}{\operatorname{PD}}
\newcommand{\wt}{\operatorname{wt}}
\newcommand{\nneg}{\Z_{\geq0}^n}
\title[A coefficient-sum identity for Grothendieck polynomials]{A coefficient-sum identity for Grothendieck polynomials}
\author{Xuanying Han}
\address{Department of Mathematics, Tianjin University of Finance and Economics,\newline Tianjin 300222, P.R. China}
\email{hanxuanying@stu.tjufe.edu.cn}

\author{Shunli Ma}
\address{Department of Mathematics, Tianjin University of Finance and Economics,\newline Tianjin 300222, P.R. China}
\email{mashunli@stu.tjufe.edu.cn}

\author{Sophie C. C. Sun}
\address{Department of Mathematics, Tianjin University of Finance and Economics,\newline Tianjin 300222, P.R. China}
\email{sophiesun@tjufe.edu.cn}

\date{November 18, 2026}
\hypersetup{pdfkeywords={Grothendieck polynomial, partial specialization, weak order, coefficient sum, Rajchgot index}}
\begin{document}
\begin{abstract}
For a permutation $w\in S_n$, write $\G_w=\sum_\alpha C_{w,\alpha}x^\alpha$ for its ordinary signed Grothendieck polynomial.
We prove the conjecture of M\'esz\'aros, Setiabrata, and St.~Dizier that $\sum_{\alpha\leq\beta}C_{w,\alpha}=1$ whenever $x^\beta$ is a monomial of highest total degree in $\G_w$, with $\alpha\leq\beta$ interpreted coordinatewise.
For every $J\subseteq\{1,\ldots,n\}$, setting the variables outside $J$ to $1$ leaves a polynomial of degree at most $\min_\beta\sum_{j\in J}\beta_j$, with the minimum over these exponents.
Using the degree theory of Pechenik, Speyer, and Weigandt, we prove this bound by descent from a dominant permutation to $w$ at constant polynomial degree in two-sided weak order, then deduce the identity by binomial cancellation.
If $p$ is the earliest position starting a $132$ pattern, we compute the common positive gap for $J=\{p\}$ and $J=\{1,\ldots,p\}$.
For double Grothendieck polynomials, we obtain an analogue in $\Z[y_1,\ldots,y_n]$ and use simultaneous partial specializations to give a sufficient condition for the joint coefficient sum to equal $1$.
\end{abstract}
\maketitle
\addtolength{\abovedisplayskip}{-0.5pt}
\addtolength{\belowdisplayskip}{-0.5pt}

\section{Introduction}
M\'esz\'aros, Setiabrata, and St.\ Dizier conjectured that the coefficients of a Grothendieck polynomial sum to $1$ in every coordinate box bounded by the exponent of a term of highest total degree~\cite[Conjecture~1.6]{MSS25}.
We prove this conjecture for arbitrary permutations and obtain a corresponding identity in $\Z[y_1,\ldots,y_n]$ for double Grothendieck polynomials.

The conjecture on sums of coefficients was one of several posed by M\'esz\'aros, Setiabrata, and St.~Dizier on Grothendieck polynomials.
Nguyen-Dang and Wang proved Conjectures~1.1--1.4 of~\cite{MSS25} on the support of ordinary Grothendieck polynomials~\cite[Corollary~5.14]{NDW26}, and Cid-Ruiz showed that the support of every double Grothendieck polynomial is an $M^\natural$-convex set~\cite[Theorem~A]{CR26}.
M\'esz\'aros, Setiabrata, and St.~Dizier proved the conjectured identity for fireworks permutations~\cite[Corollary~4.5]{MSS25}.
For permutations with a multiplicity-free Schubert polynomial, the conjecture follows from the M\"obius inversion formula of Pechenik and Satriano~\cite[Theorem~1]{PS24}, who apply Knutson's formula~\cite[Theorem~3]{Knu09}.
An alternative approach to the M\"obius identity in this case appears in~\cite[Theorem~7.12 and Section~7.3]{CCMM22}.
Chen, Fan, and Ye proved the conjecture for zero-one Grothendieck polynomials, whose nonzero coefficients are all $1$ or $-1$~\cite[Theorem~1.7]{CFY26}.
Dou, Fan, and Liu established the conjecture for permutations avoiding $1423$, $1432$, and $13254$ by showing that the support has a greatest element~\cite[Theorem~5.7(4)]{DFL26}.
In this case, the box bounded by the greatest element contains the entire support, so its coefficient sum is $1$ by Lemma~\ref{lem:one}.
For a general permutation, a box bounded by the exponent of a term of highest total degree may contain only part of the support.

For $w\in S_n$, let $\G_w(x)=\G_w(x_1,\ldots,x_n)$ denote the ordinary signed Grothendieck polynomial of Lascoux and Sch\"utzenberger~\cite{LS82}.
For $\alpha\in\nneg$, write $x^\alpha=\prod_i x_i^{\alpha_i}$, $|\alpha|=\sum_i\alpha_i$, and $\alpha(J)=\sum_{j\in J}\alpha_j$ for $J\subseteq[n]=\{1,\ldots,n\}$.
The relation $\alpha\leq\beta$ means $\alpha_i\leq\beta_i$ for every $i$.
For a nonzero polynomial $f$, let $\supp(f)=\{\alpha:[x^\alpha]f\ne0\}$, and let $f^{\topdeg}$ denote its homogeneous component of largest total degree.

\begin{theorem}\label{thm:sum}
Let $w\in S_n$, and write $\G_w=\sum_{\alpha\in\nneg}C_{w,\alpha}x^\alpha$.
For every $\beta\in\supp(\G_w^{\topdeg})$,
\[
\sum_{\substack{\alpha\in\nneg\\\alpha\leq\beta}}C_{w,\alpha}=1.
\]
\end{theorem}

The key step in our proof of Theorem~\ref{thm:sum} is the degree bound for partial specializations stated in Theorem~\ref{thm:degree} below. In Section~\ref{sec:cancellation}, we use this bound and a binomial cancellation argument to prove the identity.
For $J\subseteq[n]$, write $\G_w(x_J,\one_{J^c})$ for the polynomial obtained by setting $x_i=1$ for $i\notin J$, and define
\[
D_J(w)=\deg\G_w(x_J,\one_{J^c}),\qquad
m_J(w)=\min_{\alpha\in\supp(\G_w^{\topdeg})}\alpha(J).
\]
The specialization is nonzero, since its value when all remaining variables are $1$ is $1$.
In particular, $D_\varnothing(w)=m_\varnothing(w)=0$.

\begin{theorem}\label{thm:degree}
For every $w\in S_n$ and every $J\subseteq[n]$,
\begin{equation}\label{eq:degree}
D_J(w)\leq m_J(w).
\end{equation}
Equality holds for every $J\subseteq[n]$ if and only if $w$ is dominant, that is, $w$ avoids $132$.
\end{theorem}

By Corollary~\ref{cor:compute}, $D_J(w)$ is the Rajchgot index of a permutation obtained from $w$ by the sequence of adjacent comparisons determined by $J$.
If $p$ is the earliest position that begins a $132$ pattern, both $J=\{p\}$ and $J=[p]$ give strict inequalities.
Section~\ref{sec:equality} gives the common gap in~\eqref{eq:first-pattern-gap}.

M\'esz\'aros, Setiabrata, and St.~Dizier suggested that their conjecture on sums of coefficients should also have a double analogue~\cite[Remark~3.21]{MSS25}.
We use the normalization of double Grothendieck polynomials with cell factors $x_r+y_c-x_ry_c$ in the pipe dream formula.
Write
\[
\G_w(x;y)=\sum_{\alpha\in\nneg}C_{w,\alpha}(y)x^\alpha,
\qquad C_{w,\alpha}(y)\in\Z[y_1,\ldots,y_n].
\]
\begin{theorem}\label{thm:double-intro}
For every $w\in S_n$ and $\beta\in\supp(\G_w(x;\zero)^{\topdeg})$,
\begin{equation}\label{eq:double-intro}
\sum_{\alpha\leq\beta}C_{w,\alpha}(y)=1
\qquad\text{in }\Z[y_1,\ldots,y_n].
\end{equation}
\end{theorem}
In~\eqref{eq:double-intro}, the box bound $\beta$ is taken from the ordinary polynomial $\G_w(x;\zero)$, while the $y$ variables remain indeterminate in the sum.
Section~\ref{sec:double} extends this identity to every $\beta$ in the region of Corollary~\ref{cor:enlarged}.
It also shows that if $x^\beta y^\eta$ occurs in the homogeneous component of highest total degree in all $2n$ variables, then the joint coefficient sum in the box bounded by $(\beta,\eta)$ is $1$.
Theorem~\ref{thm:mixed-box} gives a further sufficient condition for the joint sum to equal $1$, using simultaneous partial specializations in $x$ and $y$.

\section{Preliminaries}
We recall the formulas for Grothendieck polynomials in terms of divided differences and pipe dreams, together with the degree results used below.
In particular, every permutation can be reached from a dominant permutation by descending in two-sided weak order along a chain on which the Grothendieck polynomial degree is constant.

\subsection{Divided differences and principal specialization}
For $1\leq i<n$, let $s_i=(i,i+1)$.
We use the convention that $ws_i$ interchanges positions $i,i+1$, whereas $s_iw$ interchanges the values $i,i+1$.
Let $\ell(w)$ denote the number of inversions.
A downward right cover is a step $w\to ws_i$ with $\ell(ws_i)<\ell(w)$, and a downward left cover is a step $w\to s_iw$ with $\ell(s_iw)<\ell(w)$.
In the two-sided weak order, write $v\leq w$ if a possibly empty chain of downward left or right covers leads from $w$ to $v$.

The divided difference operators are
\begin{equation}\label{eq:operators}
\partial_i f=\frac{f-s_i\cdot f}{x_i-x_{i+1}},\qquad
\bpartial_i f=\partial_i((1-x_{i+1})f),\qquad
\hpartial_i f=\partial_i(x_{i+1}f),
\end{equation}
where $s_i\cdot f$ interchanges $x_i$ and $x_{i+1}$.
Each quotient is a polynomial, and $\partial_i f$ is symmetric in these two variables.
We use the convention of~\cite[Section~2.4]{PSW24}:
\begin{equation}\label{eq:recurrence}
\G_{w_0}=x_1^{n-1}x_2^{n-2}\cdots x_{n-1},\qquad
\G_{ws_i}=\bpartial_i\G_w.
\end{equation}
Here $w_0=n(n-1)\cdots1$, and the recurrence applies whenever $\ell(ws_i)<\ell(w)$.
Expanding the definition in~\eqref{eq:operators} gives
\begin{equation}\label{eq:operator-rearrange}
\begin{aligned}
\bpartial_i f
&=\frac{(1-x_{i+1})f-(1-x_i)(s_i\cdot f)}{x_i-x_{i+1}}\\
&=\frac{(x_i-x_{i+1})f+(1-x_i)(f-s_i\cdot f)}{x_i-x_{i+1}}\\
&=f+(1-x_i)\partial_i f.
\end{aligned}
\end{equation}

\begin{lemma}[{\cite[Section~3]{FK94}, \cite[Proposition~4.4]{MSS25}}]\label{lem:one}
For every $w\in S_n$, one has $\G_w(\one)=1$.
\end{lemma}
\begin{proof}
Equation~\eqref{eq:operator-rearrange} gives $(\bpartial_i f)(\one)=f(\one)$.
The value of $\G_{w_0}$ at $\one$ is $1$, so the result follows by~\eqref{eq:recurrence} along a chain of downward right covers from $w_0$ to $w$.
\end{proof}

\subsection{Pipe dreams and highest-degree components}
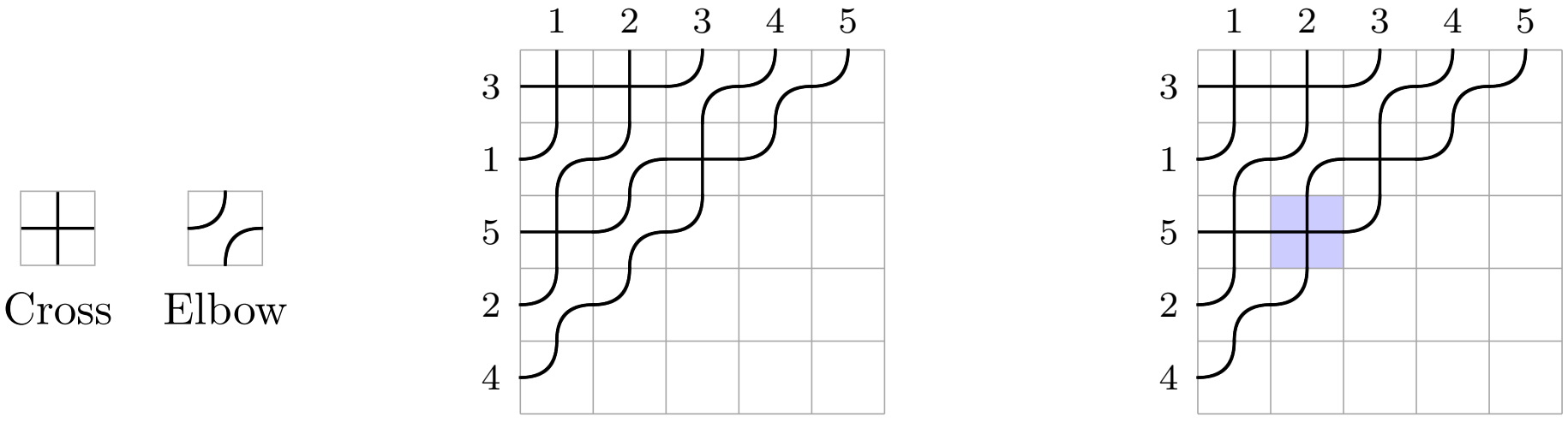
\begin{figure}[htbp]
\centering
\setlength{\unitlength}{0.8pt}
\begin{picture}(455,132)
  \put(6,59){%
    \begin{picture}(20,20)
      {\color{black!35}\linethickness{0.3pt}\put(0,0){\framebox(20,20){}}}%
      \linethickness{0.65pt}
      \put(0,10){\line(1,0){20}}
      \put(10,0){\line(0,1){20}}
    \end{picture}}
  \put(16,47){\makebox(0,0){\small Cross}}
  \put(52,59){%
    \begin{picture}(20,20)
      {\color{black!35}\linethickness{0.3pt}\put(0,0){\framebox(20,20){}}}%
      \linethickness{0.65pt}
      \qbezier(0,10)(10,10)(10,20)
      \qbezier(10,0)(10,10)(20,10)
    \end{picture}}
  \put(62,47){\makebox(0,0){\small Elbow}}
  \put(143,18){%
    \begin{picture}(100,100)
      {\color{black!35}\linethickness{0.3pt}%
        \multiput(0,0)(20,0){6}{\line(0,1){100}}
        \multiput(0,0)(0,20){6}{\line(1,0){100}}}%
      \linethickness{0.65pt}
      % Pipe entering row 1, exiting column 3.
      \put(0,90){\line(1,0){20}}
      \put(20,90){\line(1,0){20}}
      \qbezier(40,90)(50,90)(50,100)
      % Pipe entering row 2, exiting column 1.
      \qbezier(0,70)(10,70)(10,80)
      \put(10,80){\line(0,1){20}}
      % Pipe entering row 3, exiting column 5.
      \put(0,50){\line(1,0){20}}
      \qbezier(20,50)(30,50)(30,60)
      \qbezier(30,60)(30,70)(40,70)
      \put(40,70){\line(1,0){20}}
      \qbezier(60,70)(70,70)(70,80)
      \qbezier(70,80)(70,90)(80,90)
      \qbezier(80,90)(90,90)(90,100)
      % Pipe entering row 4, exiting column 2.
      \qbezier(0,30)(10,30)(10,40)
      \put(10,40){\line(0,1){20}}
      \qbezier(10,60)(10,70)(20,70)
      \qbezier(20,70)(30,70)(30,80)
      \put(30,80){\line(0,1){20}}
      % Pipe entering row 5, exiting column 4.
      \qbezier(0,10)(10,10)(10,20)
      \qbezier(10,20)(10,30)(20,30)
      \qbezier(20,30)(30,30)(30,40)
      \qbezier(30,40)(30,50)(40,50)
      \qbezier(40,50)(50,50)(50,60)
      \put(50,60){\line(0,1){20}}
      \qbezier(50,80)(50,90)(60,90)
      \qbezier(60,90)(70,90)(70,100)
      % The labels down the left margin give the Demazure product.
      \put(-8,90){\makebox(0,0){\scriptsize 3}}
      \put(-8,70){\makebox(0,0){\scriptsize 1}}
      \put(-8,50){\makebox(0,0){\scriptsize 5}}
      \put(-8,30){\makebox(0,0){\scriptsize 2}}
      \put(-8,10){\makebox(0,0){\scriptsize 4}}
      \put(10,108){\makebox(0,0){\scriptsize 1}}
      \put(30,108){\makebox(0,0){\scriptsize 2}}
      \put(50,108){\makebox(0,0){\scriptsize 3}}
      \put(70,108){\makebox(0,0){\scriptsize 4}}
      \put(90,108){\makebox(0,0){\scriptsize 5}}
    \end{picture}}
  \put(329,18){%
    \begin{picture}(100,100)
      % Highlight the extra cross in row 3, column 2.
      {\color{blue!20}\put(20,40){\rule{20\unitlength}{20\unitlength}}}%
      {\color{black!35}\linethickness{0.3pt}%
        \multiput(0,0)(20,0){6}{\line(0,1){100}}
        \multiput(0,0)(0,20){6}{\line(1,0){100}}}%
      \linethickness{0.65pt}
      % Pipe entering row 1, exiting column 3.
      \put(0,90){\line(1,0){20}}
      \put(20,90){\line(1,0){20}}
      \qbezier(40,90)(50,90)(50,100)
      % Pipe entering row 2, exiting column 1.
      \qbezier(0,70)(10,70)(10,80)
      \put(10,80){\line(0,1){20}}
      % Pipe entering row 3, exiting column 4.
      \put(0,50){\line(1,0){20}}
      \put(20,50){\line(1,0){20}}
      \qbezier(40,50)(50,50)(50,60)
      \put(50,60){\line(0,1){20}}
      \qbezier(50,80)(50,90)(60,90)
      \qbezier(60,90)(70,90)(70,100)
      % Pipe entering row 4, exiting column 2.
      \qbezier(0,30)(10,30)(10,40)
      \put(10,40){\line(0,1){20}}
      \qbezier(10,60)(10,70)(20,70)
      \qbezier(20,70)(30,70)(30,80)
      \put(30,80){\line(0,1){20}}
      % Pipe entering row 5, exiting column 5.
      \qbezier(0,10)(10,10)(10,20)
      \qbezier(10,20)(10,30)(20,30)
      \qbezier(20,30)(30,30)(30,40)
      \put(30,40){\line(0,1){20}}
      \qbezier(30,60)(30,70)(40,70)
      \put(40,70){\line(1,0){20}}
      \qbezier(60,70)(70,70)(70,80)
      \qbezier(70,80)(70,90)(80,90)
      \qbezier(80,90)(90,90)(90,100)
      % The labels down the left margin give the Demazure product.
      \put(-8,90){\makebox(0,0){\scriptsize 3}}
      \put(-8,70){\makebox(0,0){\scriptsize 1}}
      \put(-8,50){\makebox(0,0){\scriptsize 5}}
      \put(-8,30){\makebox(0,0){\scriptsize 2}}
      \put(-8,10){\makebox(0,0){\scriptsize 4}}
      \put(10,108){\makebox(0,0){\scriptsize 1}}
      \put(30,108){\makebox(0,0){\scriptsize 2}}
      \put(50,108){\makebox(0,0){\scriptsize 3}}
      \put(70,108){\makebox(0,0){\scriptsize 4}}
      \put(90,108){\makebox(0,0){\scriptsize 5}}
    \end{picture}}
  \put(39,3){\makebox(0,0){\small (a) Tiles}}
  \put(193,3){\makebox(0,0){\small (b) Reduced pipe dream}}
  \put(379,3){\makebox(0,0){\small (c) Nonreduced pipe dream}}
\end{picture}
\caption{The reduced and nonreduced pipe dreams both represent $31524$.}
\label{fig:pipe-dreams}
\end{figure}

A pipe dream is a tiling of an $n\times n$ grid by the crosses and elbows shown in Figure~\ref{fig:pipe-dreams}(a).
The pipes enter from the left and exit at the top.

Rows are numbered from top to bottom and columns from left to right.
Crosses are allowed only in cells $(r,c)$ with $r+c\leq n$, and $P$ denotes the set of crossing cells.
See~\cite[Section~1.4]{KM05} and~\cite[Definition~2.4]{MSS25}.
A pipe dream is reduced if no two pipes cross more than once. Reduced pipe dreams are the rc-graphs of~\cite{BB93}.
In a reduced pipe dream for $w$, the pipes entering in rows $1,\ldots,n$ exit in columns $w(1),\ldots,w(n)$, respectively.
For any pipe dream, the reading word records $s_{r+c-1}$ at each cross in row $r$ and column $c$, scanning each row from right to left and taking the rows from top to bottom.
Starting at the identity, multiply on the right by each reflection in this word whenever it increases length.
The resulting permutation is the Demazure product of the word.
Write $\PD(w)$ for the pipe dreams with Demazure product $w$, and let $\wt(P)_r$ count the crosses in row $r$.

In Figures~\ref{fig:pipe-dreams}(b) and~\ref{fig:pipe-dreams}(c), the entries down the left margin record the Demazure product of the reading word.
In Figure~\ref{fig:pipe-dreams}(b), the word is $s_2s_1s_4s_3$ and the row weight is $(2,1,1,0,0)$.
The additional cross in cell $(3,2)$ of Figure~\ref{fig:pipe-dreams}(c) changes the word to $s_2s_1s_4s_4s_3$.
The second $s_4$ is skipped in the Demazure product because it would decrease the length.
Thus both diagrams belong to $\PD(31524)$.

Fomin and Kirillov gave a formula for Grothendieck polynomials in the degenerate Hecke algebra~\cite[Theorem~2.3]{FK94}.
Their earlier preprint gives the corresponding double construction~\cite[Lemmas~5.2 and~5.5]{FK93}.
In our variables, the single and double pipe dream formulas of~\cite[Corollary~5.4]{KM04} take the following form~\cite[Theorem~2.3]{PSW24}.
\begin{align}
\G_w(x)&=\sum_{P\in\PD(w)}(-1)^{|P|-\ell(w)}x^{\wt(P)},\label{eq:pipe-single}\\
\G_w(x;y)&=\sum_{P\in\PD(w)}(-1)^{|P|-\ell(w)}
\prod_{(r,c)\in P}(x_r+y_c-x_ry_c).\label{eq:pipe-double}
\end{align}

With five crosses and $\ell(31524)=4$, the nonreduced pipe dream in Figure~\ref{fig:pipe-dreams}(c) contributes $-x_1^2x_2x_3^2$ to~\eqref{eq:pipe-single}.

By~\cite[Sections~1 and~2.4]{PSW24}, the double polynomials satisfy
\begin{gather}
\G_w(x;\zero)=\G_w(x),\qquad \G_w(x;y)=\G_{w^{-1}}(y;x),\label{eq:double-symmetry}\\
\G_{ws_i}(x;y)=\bpartial_i^{\,x}\G_w(x;y).\label{eq:double-recurrence}
\end{gather}
The recurrence~\eqref{eq:double-recurrence} holds whenever $\ell(ws_i)<\ell(w)$.
Since $(s_iw)^{-1}=w^{-1}s_i$, the corresponding recurrence for a left descent $i$ of $w$ is
\[
\G_{s_iw}(x;y)=\bpartial_i^{\,y}\G_w(x;y),
\]
where $\bpartial_i^{\,y}$ acts on the $y$ variables.

Set
\[
d(w)=\deg\G_w,\qquad F_w=(-1)^{d(w)-\ell(w)}\G_w^{\topdeg}.
\]
The polynomial $F_w$ is the Castelnuovo--Mumford polynomial denoted $\mathfrak{CM}_w$ in~\cite{PSW24}.
Formula~\eqref{eq:pipe-single} implies
\begin{equation}\label{eq:top-pipe}
d(w)=\max_{P\in\PD(w)}|P|,\qquad
F_w=\sum_{\substack{P\in\PD(w)\\|P|=d(w)}}x^{\wt(P)}.
\end{equation}
Indeed, all contributions to a fixed monomial have the same sign.
Thus $F_w$ has nonnegative coefficients, and its support equals that of $\G_w^{\topdeg}$.
Transposition of pipe dreams gives $d(w)=d(w^{-1})$.

\begin{lemma}[{\cite[Lemma~5.1]{PSW24}}]\label{lem:degree-monotone}
If $v,w\in S_n$ and $v\leq w$ in the two-sided weak order, then $d(v)\leq d(w)$.
\end{lemma}

\subsection{A dominant permutation of the same degree}
A permutation $a$ is dominant if it avoids $132$: there are no $p<q<r$ with $a(p)<a(r)<a(q)$.
For any $w\in S_n$, write $c_i(w)=\#\{j>i:w(j)<w(i)\}$ for its inversion code.
For dominant $a$, the standard formula is
\begin{equation}\label{eq:dominant}
\G_a=x^{c(a)}.
\end{equation}
This is the ordinary specialization of Lascoux's double product formula~\cite[Lemma~2.10]{Las90}.

Let $L_i(w)$ be the largest length of an increasing subsequence of $w(i)w(i+1)\cdots w(n)$ that begins with $w(i)$, and define the Rajchgot code and index by
\[
r_i(w)=n-i+1-L_i(w),\qquad \raj(w)=\sum_{i=1}^n r_i(w).
\]
The degree formula of~\cite[Theorem~5.8]{PSW24} is $d(w)=\raj(w)$.
Dreyer, M\'esz\'aros, and St.~Dizier proved this formula using climbing chains~\cite[Corollary~8.10]{DMD24}.

\begin{proposition}
For every $w\in S_n$, there is a chain of downward left or right covers\label{prop:ancestor}
\[
u_0\longrightarrow u_1\longrightarrow\cdots\longrightarrow u_m=w
\]
such that $u_0$ is dominant and $\deg\G_{u_j}=\deg\G_w$ for every $0\leq j\leq m$.
\end{proposition}
\begin{proof}
The proof of~\cite[Theorem~5.8]{PSW24} gives a dominant permutation $u_0$ at or above $w$ in the two-sided weak order.
It also gives $\deg\G_{u_0}=\deg\G_w$.
By Lemma~\ref{lem:degree-monotone}, the degree cannot increase along a descending chain from $u_0$ to $w$.
The two endpoint degrees agree, so the degree is constant along the chain.
\end{proof}

\section{Partial specialization}\label{sec:partial}
We compute $D_J(w)$ by moving the retained variables to the first $|J|$ positions.
Each move updates the permutation, and the degree of the resulting Grothendieck polynomial gives the degree of the original specialization.

Define the right and left downward operators on $S_n$ by
\[
\rho_i(w)=\begin{cases}ws_i,&\ell(ws_i)<\ell(w),\\w,&\ell(ws_i)>\ell(w),\end{cases}
\qquad
\lambda_i(w)=\begin{cases}s_iw,&\ell(s_iw)<\ell(w),\\w,&\ell(s_iw)>\ell(w).\end{cases}
\]
These operators give the downward left and right actions of the $0$-Hecke monoid described in~\cite[Appendix~A]{PSW24}.
\begin{lemma}[{\cite[Lemma~A.5]{PSW24}}]\label{lem:commute}
For all $1\leq i,j<n$, one has $\lambda_i\rho_j=\rho_j\lambda_i$.
\end{lemma}

For any polynomial $f$, equation~\eqref{eq:operator-rearrange} and the symmetry of $\bpartial_i f$ give
\begin{equation}\label{eq:move-operator}
f(\ldots,1,z,\ldots)
=(\bpartial_i f)(\ldots,1,z,\ldots)
=(\bpartial_i f)(\ldots,z,1,\ldots).
\end{equation}
If $\ell(ws_i)>\ell(w)$, then $\G_w=\bpartial_i\G_{ws_i}$ is symmetric in $x_i,x_{i+1}$, so $\bpartial_i\G_w=\G_w$.
Together with~\eqref{eq:recurrence}, this gives $\bpartial_i\G_w=\G_{\rho_i(w)}$ for every $w$, as also recorded in~\cite[Appendix~A]{PSW24}.
Hence
\begin{equation}\label{eq:move}
\G_w(\ldots,1,z,\ldots)=\G_{\rho_i(w)}(\ldots,z,1,\ldots).
\end{equation}

\begin{lemma}\label{lem:specialize}
Fix $J=\{j_1<\cdots<j_k\}\subseteq[n]$.
There is a composition $T_J$ of right downward operators, depending only on $J$, such that $v=T_J(w)$ has increasing entries in positions $k+1,\ldots,n$ for every $w\in S_n$.
The polynomial $\G_v$ depends only on $x_1,\ldots,x_k$, and
\begin{equation}\label{eq:specialize}
\G_w(x_J,\one_{J^c})=\G_v(x_{j_1},\ldots,x_{j_k},0,\ldots,0).
\end{equation}
Consequently,
\begin{equation}\label{eq:T-properties}
D_J(w)=d(v).
\end{equation}
\end{lemma}
\begin{proof}
By~\eqref{eq:move}, when the arguments at positions $i,i+1$ are $(1,z)$, we may replace them by $(z,1)$ and replace the current permutation $u$ by $\rho_i(u)$.
Together, these changes preserve the specialized polynomial.
Move the retained variables in order of their indices $j_1,\ldots,j_k$.
At stage $s$, the preceding moves have affected only positions less than $j_s$ and placed the earlier retained variables in the first $s-1$ positions.
Thus the arguments in positions $s,\ldots,j_s$ are $(1,\ldots,1,x_{j_s})$.
Applying the rule at indices $j_s-1,j_s-2,\ldots,s$ moves $x_{j_s}$ to position $s$.

The last $n-k$ arguments are now $1$, so applying the rule there with $z=1$ preserves the argument list and the specialized polynomial.
Apply $\rho_{k+1},\ldots,\rho_{n-1}$ in that order for $\max(n-k-1,0)$ full passes to sort the tail of the permutation.
The indices used in both stages depend only on $J$, so the corresponding operators define a fixed composition $T_J$.
Writing $v=T_J(w)$, we obtain
\[
\G_w(x_J,\one_{J^c})=\G_v(x_{j_1},\ldots,x_{j_k},1,\ldots,1).
\]

For $k<n$, the ascents in the tail make $\G_v$ symmetric in $x_{k+1},\ldots,x_n$.
Formula~\eqref{eq:pipe-single} shows that $\G_v$ is independent of $x_n$, since there are no crosses in row $n$.
By symmetry it is independent of all the tail variables.
Thus the trailing entries can be set to $0$, giving~\eqref{eq:specialize}.
Renaming the retained variables preserves total degree, giving~\eqref{eq:T-properties}.
\end{proof}

\begin{example}\label{ex:partial-31524}
Take $w=31524$ and $J=\{2,3\}$.
Applying~\eqref{eq:move} at indices $1$ and $2$ in order changes the arguments from $(1,x_2,x_3,1,1)$ to $(x_2,x_3,1,1,1)$ and updates the permutation by
\[
31524\xrightarrow{\rho_1}13524\xrightarrow{\rho_2}13524.
\]
The second move shifts a retained variable one position to the left even though $\rho_2$ fixes the permutation, since the entries in positions $2$ and $3$ of $13524$ are increasing.
The last three entries of $13524$ are $5,2,4$.
The first pass applies $\rho_3$ and then $\rho_4$, giving
\[
13524\xrightarrow{\rho_3}13254\xrightarrow{\rho_4}13245.
\]
The tail $2,4,5$ is now increasing, so the second pass leaves the permutation unchanged.
Thus $T_J(w)=13245$.
Equation~\eqref{eq:specialize} gives
\[
\G_{31524}(1,x_2,x_3,1,1)
=\G_{13245}(x_2,x_3,0,0,0)
=x_2+x_3-x_2x_3,
\]
where the last equality follows from~\eqref{eq:pipe-single} for $13245=s_2$.
Hence $D_{\{2,3\}}(31524)=d(13245)=2$.
\end{example}

\begin{corollary}\label{cor:left-degree}
For every $w\in S_n$, $J\subseteq[n]$, and $1\leq i<n$,
\[
D_J(\lambda_i(w))\leq D_J(w).
\]
\end{corollary}
\begin{proof}
Since $T_J$ is a composition of right downward operators, it commutes with $\lambda_i$ by Lemma~\ref{lem:commute}.
Together with~\eqref{eq:T-properties} and Lemma~\ref{lem:degree-monotone}, this gives
\[
D_J(\lambda_i(w))=d(T_J(\lambda_i(w)))
=d(\lambda_i(T_J(w)))\leq d(T_J(w))=D_J(w).
\qedhere
\]
\end{proof}

\begin{corollary}\label{cor:compute}
For every $w\in S_n$ and $J\subseteq[n]$,
\[
D_J(w)=\raj(T_J(w)).
\]
\end{corollary}
\begin{proof}
Combine~\eqref{eq:T-properties} with the degree formula $d(v)=\raj(v)$ of~\cite[Theorem~5.8]{PSW24}.
\end{proof}
Thus $D_J(w)$ can be computed by comparing adjacent entries and finding the lengths of the required longest increasing subsequences, without expanding $\G_w$.

\section{Supports of the top homogeneous components}\label{sec:highest-supports}
We now turn to $m_J(w)$, the other side of the degree inequality.
Consider a cover from $w$ down to $v$ with $d(v)=d(w)$. For a left cover, the top homogeneous components have the same support. For a right cover, we obtain the lower bounds on $m_J(v)$ needed for the induction.

\begin{lemma}\label{lem:left-support}
Suppose $v=s_iw$, $\ell(v)<\ell(w)$, and $d(v)=d(w)$.
Then $\supp(F_v)=\supp(F_w)$, and hence $m_J(v)=m_J(w)$ for every $J\subseteq[n]$.
\end{lemma}
\begin{proof}
Since $d(v)=d(w)$, the degree formula gives $\raj(v)=\raj(w)$.
By~\cite[Lemma~4.12]{PSW24}, the two permutations have the same Rajchgot code.
The proportionality classification in~\cite[Section~1]{PSW24} gives $F_v=cF_w$ with $c>0$, since both polynomials are nonzero and have nonnegative coefficients.
Their supports therefore agree, so the minima defining $m_J$ also agree.
\end{proof}

\begin{lemma}[{\cite[Proposition~6.6]{PSW24}}]\label{lem:right-top}
If $v=ws_i$, $\ell(v)<\ell(w)$, and $d(v)=d(w)$, then $F_v=\hpartial_i F_w$.
\end{lemma}

\begin{lemma}\label{lem:positive-estimate}
Suppose $v=ws_i$, $\ell(v)<\ell(w)$, and $d(v)=d(w)$.
Let $J\subseteq[n]$. If $J$ contains both $i,i+1$ or neither of them, then
\begin{equation}\label{eq:both-neither}
m_J(v)\geq m_J(w).
\end{equation}
If $J$ contains exactly one of $i,i+1$, set $J_+=(J\setminus\{i,i+1\})\cup\{i+1\}$.
Then
\begin{equation}\label{eq:one-index}
m_J(v)\geq m_{J_+}(w)+1.
\end{equation}
\end{lemma}
\begin{proof}
By Lemma~\ref{lem:right-top}, $F_v=\hpartial_i F_w$.
Both polynomials have nonnegative coefficients by~\eqref{eq:top-pipe}.
For $a,b\geq0$,
\begin{equation}\label{eq:monomial}
\hpartial_i(x_i^a x_{i+1}^b)=
\begin{cases}
\displaystyle\sum_{r=0}^{a-b-2}x_i^{a-1-r}x_{i+1}^{b+1+r},&a\geq b+2,\\[5pt]
0,&a=b+1,\\[3pt]
\displaystyle-\sum_{r=0}^{b-a}x_i^{b-r}x_{i+1}^{a+r},&a\leq b.
\end{cases}
\end{equation}
Every nonzero contribution preserves $a+b$ and all other exponents.
If $J$ contains both $i,i+1$ or neither of them, every contribution from $x^\alpha$ to $x^\gamma$ satisfies $\gamma(J)=\alpha(J)$.
Thus $\gamma(J)\geq m_J(w)$ for every $\gamma\in\supp(F_v)$, proving~\eqref{eq:both-neither}.

Now suppose $J$ contains exactly one of $i,i+1$, and put $E=J\setminus\{i,i+1\}$.
A monomial in the support of $F_v$ has positive coefficient, so at least one monomial of $F_w$ contributes positively to it.
Since $F_w$ has nonnegative coefficients, this contribution comes from the first case of~\eqref{eq:monomial}, with input exponents $a,b$ satisfying $a\geq b+2$.
For this positive contribution from $x^\alpha$ to $x^\gamma$, both $\gamma_i$ and $\gamma_{i+1}$ are at least $\alpha_{i+1}+1$, and $\gamma(E)=\alpha(E)$.
Since $J$ contains exactly one of $i,i+1$, we obtain
\[
\gamma(J)\geq\alpha(E)+\alpha_{i+1}+1
=\alpha(J_+)+1\geq m_{J_+}(w)+1.
\]
Taking the minimum over $\gamma\in\supp(F_v)$ proves~\eqref{eq:one-index}.
\end{proof}

\section{The degree bound for partial specializations}
We combine the estimates of Sections~\ref{sec:partial} and~\ref{sec:highest-supports} to prove the inequality in Theorem~\ref{thm:degree} by induction along a chain from a dominant permutation to $w$ on which $d$ is constant.
We first treat a right cover and defer the characterization of equality to Section~\ref{sec:equality}.

\begin{proposition}\label{prop:right-transport}
Suppose $v=ws_i$, $\ell(v)<\ell(w)$, and $d(v)=d(w)$.
If $D_A(w)\leq m_A(w)$ for every $A\subseteq[n]$, then $D_J(v)\leq m_J(v)$ for every $J\subseteq[n]$.
\end{proposition}
\begin{proof}
Fix $J\subseteq[n]$.

\smallskip\noindent\emph{Case 1. $J$ contains both $i,i+1$ or neither.}
If both indices belong to $J$, setting the other variables to $1$ commutes with $\bpartial_i$, which does not increase total degree.
If neither belongs to $J$, setting $x_i=x_{i+1}=1$ in~\eqref{eq:operator-rearrange} shows that the two specialized polynomials agree.
In either case $D_J(v)\leq D_J(w)$.
The hypothesis and~\eqref{eq:both-neither} then give
\[
D_J(v)\leq D_J(w)\leq m_J(w)\leq m_J(v).
\]

\smallskip\noindent\emph{Case 2. $J$ contains exactly one of $i,i+1$.}
Put $J_+=(J\setminus\{i,i+1\})\cup\{i+1\}$.
Write $z$ for the retained argument in positions $i,i+1$ and specialize the other arguments according to $J$.
By~\eqref{eq:recurrence} and~\eqref{eq:move-operator},
\[
\G_w(\ldots,1,z,\ldots)
=\G_v(\ldots,1,z,\ldots)
=\G_v(\ldots,z,1,\ldots).
\]
The degree is therefore $D_{J_+}(w)$ for either retained position on the $v$ side.
The hypothesis and~\eqref{eq:one-index} now give
\[
D_J(v)=D_{J_+}(w)\leq m_{J_+}(w)<m_J(v).
\qedhere
\]
\end{proof}

\begin{proof}[Proof of the inequality in Theorem~\ref{thm:degree}]
By Proposition~\ref{prop:ancestor}, choose a dominant permutation $a$ and a descending chain from $a$ to $w$ on which $d$ is constant.
By~\eqref{eq:dominant}, for every $J\subseteq[n]$ we have
\[
D_J(a)=c(a)(J)=m_J(a).
\]
For a right cover $u\mapsto v=us_i$ on this chain, Proposition~\ref{prop:right-transport} shows that if $D_A(u)\leq m_A(u)$ for every $A\subseteq[n]$, then $D_J(v)\leq m_J(v)$ for every $J\subseteq[n]$.
For a left cover $u\mapsto v=s_iu$ on the chain, Corollary~\ref{cor:left-degree} and Lemma~\ref{lem:left-support} give
\[
D_J(v)\leq D_J(u)\leq m_J(u)=m_J(v).
\]
Induction down this chain proves~\eqref{eq:degree}.
\end{proof}

\section{Binomial cancellation}\label{sec:cancellation}
We deduce the identity of Theorem~\ref{thm:sum} from the degree bound by expanding a polynomial in the variables $1-x_i$.
We work over a coefficient field $K$ of characteristic zero so that the same argument applies to both ordinary and double Grothendieck polynomials.
For $\beta\in\nneg$, define the linear functional $\Lambda_\beta\colon K[x_1,\ldots,x_n]\to K$ by
\[
\Lambda_\beta(f)=\sum_{\alpha\leq\beta}[x^\alpha]f.
\]
We take $K=\Q$ for ordinary Grothendieck polynomials and $K=\Q(y_1,\ldots,y_n)$ for double Grothendieck polynomials.

\begin{lemma}\label{lem:cancellation}
Let $K$ be a field of characteristic zero.
Let $f\in K[x_1,\ldots,x_n]$ satisfy $f(\one)=1$, and fix $\beta\in\nneg$. Suppose that for every nonempty $J\subseteq[n]$,
\begin{equation}\label{eq:relaxed-bound}
\deg f(x_J,\one_{J^c})\leq\beta(J)+|J|-1.
\end{equation}
Then $\Lambda_\beta(f)=1$.
\end{lemma}
\begin{proof}
Write $H_f(t)=f(1-t_1,\ldots,1-t_n)=\sum_\gamma k_\gamma t^\gamma$.
Its constant coefficient is $k_{\zero}=f(\one)=1$.
Consider a nonconstant monomial with $k_\gamma\ne0$, and set $J=\{i:\gamma_i>0\}$.
This monomial survives unchanged in $H_f(t_J,\zero_{J^c})$.
The change of variables $x_j=1-t_j$ preserves total degree.
Consequently,
\[
|\gamma|\leq\deg H_f(t_J,\zero_{J^c})
=\deg f(x_J,\one_{J^c})\leq\beta(J)+|J|-1.
\]
There must be some $i\in J$ with $1\leq\gamma_i\leq\beta_i$.
Otherwise $\gamma_i\geq\beta_i+1$ for every $i\in J$, giving $|\gamma|\geq\beta(J)+|J|$, a contradiction.

Because the box condition is coordinatewise, the binomial theorem expresses the contribution of $\prod_j(1-x_j)^{\gamma_j}$ as the following product of truncated binomial sums, one for each variable.
\begin{equation}\label{eq:binomial-functional}
\Lambda_\beta\left(\prod_{j=1}^n(1-x_j)^{\gamma_j}\right)
=\prod_{j=1}^n\left(\sum_{r=0}^{\min(\beta_j,\gamma_j)}(-1)^r\binom{\gamma_j}{r}\right).
\end{equation}
For each nonconstant term of $H_f$, the index $i$ found above satisfies $1\leq\gamma_i\leq\beta_i$, so the $i$th factor contains the entire binomial sum and equals $(1-1)^{\gamma_i}=0$.
Since $f(x)=H_f(\one-x)$, only the constant term contributes, giving $\Lambda_\beta(f)=k_{\zero}=1$.
\end{proof}

\begin{proof}[Proof of Theorem~\ref{thm:sum}]
Let $\beta\in\supp(\G_w^{\topdeg})$.
By Theorem~\ref{thm:degree}, for every nonempty $J\subseteq[n]$,
\[
\deg\G_w(x_J,\one_{J^c})=D_J(w)\leq m_J(w)\leq\beta(J)
\leq\beta(J)+|J|-1.
\]
Apply Lemma~\ref{lem:cancellation} to $f=\G_w$, using Lemma~\ref{lem:one}.
\end{proof}

\begin{corollary}\label{cor:enlarged}
Let $w\in S_n$ and $\beta\in\nneg$. Suppose that for every nonempty $J\subseteq[n]$,
\begin{equation}\label{eq:enlarged-region}
\beta(J)\geq D_J(w)-|J|+1.
\end{equation}
Then $\sum_{\alpha\leq\beta}C_{w,\alpha}=1$. In particular, this identity holds whenever $\eta\leq\beta$ for some $\eta\in\supp(\G_w^{\topdeg})$.
\end{corollary}
\begin{proof}
The first assertion is Lemma~\ref{lem:cancellation} applied to $\G_w$.
For the second, Theorem~\ref{thm:degree} gives $D_J(w)\leq m_J(w)\leq\eta(J)\leq\beta(J)$ for every $J$.
\end{proof}

\begin{example}\label{ex:1423}
A direct application of~\eqref{eq:recurrence} gives
\[
\G_{1423}=x_1^2+x_1x_2+x_2^2-x_1^2x_2-x_1x_2^2.
\]
The support of its top homogeneous component consists of $(2,1,0,0)$ and $(1,2,0,0)$.
For $\beta=(2,1,0,0)$, the terms with exponent at most $\beta$ are
\[
x_1^2+x_1x_2-x_1^2x_2,
\]
whose coefficient sum is $1+1-1=1$.

Both $\G_{1423}(x_1,1)=1$ and $\G_{1423}(1,x_2)=1$.
Since $x_3,x_4$ are absent,
\[
D_J(1423)=\begin{cases}3,&\{1,2\}\subseteq J,\\0,&\text{otherwise.}\end{cases}
\]
For $J=\{1\}$, the minimum first coordinate among the exponents of terms of highest total degree is $m_J(1423)=1$, whereas $D_J(1423)=0$.

Now take $\beta'=(1,1,0,0)$.
It does not dominate either exponent in the top homogeneous component and does not satisfy the stronger bounds $\beta'(J)\geq D_J(1423)$, since $D_{\{1,2\}}(1423)=3>2$.
If $J$ contains both $1$ and $2$, then $\beta'(J)=2$ and $D_J(1423)=3\leq\beta'(J)+|J|-1$ because $|J|\geq2$.
For every other nonempty $J$, we have $D_J(1423)=0$ and $\beta'(J)+|J|-1\geq0$.
Thus $\beta'$ satisfies~\eqref{eq:enlarged-region}, and Corollary~\ref{cor:enlarged} gives a box sum of $1$.
Indeed, the only term in the box is $x_1x_2$, with coefficient $1$.
\end{example}

\section{Double Grothendieck polynomials}\label{sec:double}
We first apply the cancellation lemma to $\G_w(x;y)$ as a polynomial in $x$ with coefficients depending on $y$.
We then consider boxes in both sets of exponents and use simultaneous partial specializations to obtain a further sufficient condition for the joint sum to equal $1$.

\subsection{Specializing one set of variables}
Regard $y_1,\ldots,y_n$ as indeterminates, and let $\deg_x$ denote total degree in $x$ over $\Q(y_1,\ldots,y_n)$.
We consider total degree in all $2n$ variables in Corollary~\ref{cor:double-box}.

\begin{lemma}\label{lem:double-specialize}
Let $J=\{j_1<\cdots<j_k\}\subseteq[n]$ and $v=T_J(w)$, with $T_J$ as in Lemma~\ref{lem:specialize}.
Among the $x$ variables, $\G_v(x;y)$ depends only on $x_1,\ldots,x_k$, and
\begin{equation}\label{eq:double-specialize}
\G_w(x_J,\one_{J^c};y)
=\G_v(x_{j_1},\ldots,x_{j_k},0,\ldots,0;y).
\end{equation}
Moreover,
\[
\deg_x\G_w(x_J,\one_{J^c};y)=D_J(w),\qquad
\G_w(\one;y)=1.
\]
\end{lemma}
\begin{proof}
Work over $K=\Q(y_1,\ldots,y_n)$.
The recurrence~\eqref{eq:double-recurrence} and the identity~\eqref{eq:move-operator} remain valid for polynomials in $K[x_1,\ldots,x_n]$.
As in Section~\ref{sec:partial}, they imply
\[
\G_w(\ldots,1,z,\ldots;y)
=\G_{\rho_i(w)}(\ldots,z,1,\ldots;y).
\]
Apply the same sequence of comparisons as in the proof of Lemma~\ref{lem:specialize}, with the $y$ variables fixed.
The resulting permutation has an increasing tail, so its double Grothendieck polynomial is symmetric in adjacent tail $x$ variables.
Since $x_n$ is absent by~\eqref{eq:pipe-double}, the argument of Lemma~\ref{lem:specialize} shows that all tail $x$ variables are absent.
This proves~\eqref{eq:double-specialize}.

For any permutation $u$, formula~\eqref{eq:pipe-double} gives $\deg_x\G_u(x;y)\leq d(u)$, since each cell contributes at most one to the total degree in $x$.
Setting $y=\zero$ gives the ordinary polynomial of degree $d(u)$, so equality holds.
For $v=T_J(w)$, the right side of~\eqref{eq:double-specialize} therefore has degree $d(v)=D_J(w)$ by~\eqref{eq:T-properties}.
Finally, every cell factor in~\eqref{eq:pipe-double} becomes $1$ at $x=\one$, so
\[
\G_w(\one;y)=\G_w(\one;\zero)=1.
\qedhere
\]
\end{proof}

\begin{theorem}\label{thm:double-region}
Write $\G_w(x;y)=\sum_\alpha C_{w,\alpha}(y)x^\alpha$.
For every $\beta\in\nneg$ satisfying~\eqref{eq:enlarged-region},
\[
\sum_{\alpha\leq\beta}C_{w,\alpha}(y)=1
\qquad\text{in }\Z[y_1,\ldots,y_n].
\]
In particular, this holds whenever $\beta$ dominates an exponent in $\supp(\G_w(x;\zero)^{\topdeg})$.
\end{theorem}
\begin{proof}
Apply Lemma~\ref{lem:cancellation} over $K=\Q(y_1,\ldots,y_n)$ to $f(x)=\G_w(x;y)$.
Lemma~\ref{lem:double-specialize} identifies the degrees of its partial specializations with $D_J(w)$ and gives $f(\one)=1$.
Condition~\eqref{eq:enlarged-region} is precisely the bound~\eqref{eq:relaxed-bound}.
Since $C_{w,\alpha}(y)\in\Z[y]$, the equality holds in $\Z[y]$.
The last assertion follows from Theorem~\ref{thm:degree}, as in Corollary~\ref{cor:enlarged}.
\end{proof}
Theorem~\ref{thm:double-intro} is the special case in which $\beta$ itself is the exponent of a term of highest total degree in $\G_w(x;\zero)$.

\begin{example}\label{ex:double132}
For $w=132$, the double pipe dream formula gives
\[
\G_{132}(x;y)=1-(1-x_1)(1-x_2)(1-y_1)(1-y_2).
\]
Put $q=(1-y_1)(1-y_2)$.
Then
\[
\G_{132}(x;y)=(1-q)+qx_1+qx_2-qx_1x_2.
\]
The ordinary polynomial $x_1+x_2-x_1x_2$ has just one term of highest total degree, with exponent $(1,1,0)$.
The smaller bound $\beta=(1,0,0)$ also satisfies~\eqref{eq:enlarged-region}.
The coefficients of the selected $x$ monomials sum to $(1-q)+q=1$.
\end{example}

Summing the coefficients of $y^\delta$ with $\delta\leq\eta$ on both sides of the identity in Theorem~\ref{thm:double-region} gives the following joint coefficient identity.
By~\cite[Theorem~1.4]{PSW24}, projecting the support of the top homogeneous component of $\G_w(x;y)$ onto the coordinates of the $x$ exponents gives $\supp(\G_w(x;\zero)^{\topdeg})$. Here the total degree is taken in all $2n$ variables.

\begin{corollary}\label{cor:double-box}
Write
\[
\G_w(x;y)=\sum_{\alpha,\delta\in\nneg}c_{w,\alpha,\delta}x^\alpha y^\delta.
\]
For any $\beta\in\nneg$ satisfying~\eqref{eq:enlarged-region} and any $\eta\in\nneg$,
\begin{equation}\label{eq:double-box}
\sum_{\substack{\alpha\leq\beta\\\delta\leq\eta}}c_{w,\alpha,\delta}=1.
\end{equation}
In particular,~\eqref{eq:double-box} holds whenever $(\beta,\eta)$ belongs to the support of the highest-degree homogeneous component of $\G_w(x;y)$, with total degree taken in all $2n$ variables.
\end{corollary}

\subsection{Specializing both sets of variables}
For $K\subseteq[n]$, let $L_K$ be the composition obtained from $T_K$ by replacing each right downward operator $\rho_i$ with the corresponding left downward operator $\lambda_i$, in the same order.
For $J,K\subseteq[n]$, let $D_{J,K}(w)$ denote the total degree in the retained $x$ variables after setting $x_i=1$ for $i\notin J$ and $y_i=1$ for $i\notin K$. Thus
\[
D_{J,K}(w)=\deg_x\G_w(x_J,\one_{J^c};y_K,\one_{K^c}).
\]
This specialization takes the value $1$ at $x_J=\one$.

Write $K=\{k_1<\cdots<k_q\}$ and put $u=L_K(w)$. Since inversion interchanges $\rho_i$ and $\lambda_i$, we have $u^{-1}=T_K(w^{-1})$.
Applying~\eqref{eq:double-specialize} to $w^{-1}$ and using the symmetry in~\eqref{eq:double-symmetry} to exchange the two sets of variables gives
\[
\G_w(x_J,\one_{J^c};y_K,\one_{K^c})
=\G_u(x_J,\one_{J^c};y_{k_1},\ldots,y_{k_q},0,\ldots,0).
\]
Setting the remaining $y$ variables to zero gives the ordinary specialization.
Since these successive specializations cannot increase the total degree in $x$, we have
\[
D_J(u)=\deg_x\G_u(x_J,\one_{J^c};\zero)
\leq D_{J,K}(w)
\leq\deg_x\G_u(x_J,\one_{J^c};y)=D_J(u),
\]
where the first and last equalities follow from~\eqref{eq:double-symmetry} and Lemma~\ref{lem:double-specialize}, respectively.
Corollary~\ref{cor:compute} therefore gives
\[
D_{J,K}(w)=D_J(L_K(w))=\raj(T_J(L_K(w))).
\]

\begin{theorem}\label{thm:mixed-box}
Let $\beta,\eta\in\nneg$. Suppose that for every pair of nonempty subsets $J,K\subseteq[n]$,
\begin{equation}\label{eq:mixed-region}
D_{J,K}(w)\leq
\max\{\beta(J)+|J|-1,\ \eta(K)+|K|-1\}.
\end{equation}
Then the joint coefficient sum in~\eqref{eq:double-box} is $1$.
\end{theorem}
\begin{proof}
Set $H(t,s)=\G_w(\one-t;\one-s)$. Its constant term is $1$, and each cell factor becomes $1-t_rs_c$. Thus each monomial $t^\gamma s^\kappa$ of $H$ satisfies $|\gamma|=|\kappa|$.

For a nonconstant monomial $t^\gamma s^\kappa$, put $J=\{i:\gamma_i>0\}$ and $K=\{i:\kappa_i>0\}$. Both sets are nonempty, and the monomial survives with all other variables set to $0$. The substitution $x=\one-t$, $y=\one-s$ identifies this specialization of $H$ with the corresponding specialization of $\G_w$ and preserves total degree from $x_J$ to $t_J$. Hence
\[
|\gamma|=|\kappa|\leq\deg_t H(t_J,\zero_{J^c};s_K,\zero_{K^c})=D_{J,K}(w),
\]
where $\deg_t$ is total degree in the $t$ variables.

The joint coefficient sum of $(\one-x)^\gamma(\one-y)^\kappa$ factors into two sums, one over the $x$ exponents bounded by $\beta$ and one over the $y$ exponents bounded by $\eta$. Each sum is given by~\eqref{eq:binomial-functional}.
A vanishing factor on either side suffices. The maximum in~\eqref{eq:mixed-region} ensures that either $|\gamma|\leq\beta(J)+|J|-1$ or $|\kappa|\leq\eta(K)+|K|-1$.
As in Lemma~\ref{lem:cancellation}, the first bound gives some $i\in J$ with $1\leq\gamma_i\leq\beta_i$, and the second gives some $j\in K$ with $1\leq\kappa_j\leq\eta_j$.
In either case, the corresponding binomial factor vanishes. Thus the constant term contributes the entire joint sum, which is $1$.
\end{proof}

The operators $T_J$ and $L_K$ commute by Lemma~\ref{lem:commute}.
Lemma~\ref{lem:degree-monotone} then gives
\[
D_{J,K}(w)\leq\min\{D_J(w),D_K(w^{-1})\}.
\]
Consequently~\eqref{eq:mixed-region} holds if $\beta$ satisfies~\eqref{eq:enlarged-region} for $w$ or if $\eta$ satisfies it for $w^{-1}$. Example~\ref{ex:mixed-box} gives a pair outside both regions.

\begin{example}\label{ex:mixed-box}
For $w=231$, the pipe dream formula gives
\[
\G_w(x;y)=(x_1+y_1-x_1y_1)(x_2+y_1-x_2y_1).
\]
Take $\beta=(0,1,0)$ and $\eta=(1,0,0)$. The singleton degree is $D_{\{1\}}(w)=1>\beta_1$, and $D_{\{1\}}(w^{-1})=2>\eta_1$. Neither condition applies.

If $1\notin K$, both factors specialize to $1$. If $1\in K$, each factor with $i\in J\cap\{1,2\}$ has degree one in $x_i$, and the other factors specialize to $1$. Hence
\[
D_{J,K}(w)=
\begin{cases}
0,&1\notin K,\\
|J\cap\{1,2\}|,&1\in K.
\end{cases}
\]
For nonempty $J,K$, the bounds on the right of~\eqref{eq:mixed-region} are nonnegative.
If $D_{J,K}(w)=1$, then $1\in K$ gives $\eta(K)+|K|-1\geq1$.
If $D_{J,K}(w)=2$, then $\{1,2\}\subseteq J$ gives $\beta(J)+|J|-1\geq2$.
Thus~\eqref{eq:mixed-region} holds. The only monomial in the joint box is $x_2y_1$, with coefficient $1$.
\end{example}

\section{Singleton specializations and equality}\label{sec:equality}
We return to the equality statement in Theorem~\ref{thm:degree}.
If $w$ contains a $132$ pattern, we show that the singleton and prefix bounds first become strict at the earliest position at which such a pattern begins, and we compute their common gap.

\begin{proposition}\label{prop:singleton}
For every $w\in S_n$ and $j\in[n]$, put $a_j=\min\{w(1),\ldots,w(j)\}$.
Then
\begin{equation}\label{eq:singleton}
\G_w(1,\ldots,1,x_j,1,\ldots,1)=x_j^{a_j-1},
\qquad D_{\{j\}}(w)=a_j-1.
\end{equation}
\end{proposition}
\begin{proof}
For $J=\{j\}$, the operators $\rho_{j-1},\rho_{j-2},\ldots,\rho_1$ move the minimum of the first $j$ entries into the first position.
The remaining passes in $T_J$ sort the tail, giving
\[
T_{\{j\}}(w)=(a_j,1,\ldots,a_j-1,a_j+1,\ldots,n).
\]
This permutation is dominant with inversion code $(a_j-1,0,\ldots,0)$, so~\eqref{eq:singleton} follows from~\eqref{eq:dominant} and Lemma~\ref{lem:specialize}.
\end{proof}

\begin{proposition}\label{prop:prefix}
Let $r(w)=(r_1(w),\ldots,r_n(w))$ be the Rajchgot code.
For $1\leq k\leq n$, let $v_k$ agree with $w$ in its first $k$ positions and have its remaining entries in increasing order.
Then
\[
m_{[k]}(w)=\sum_{i=1}^k r_i(w),\qquad
D_{[k]}(w)=\raj(v_k).
\]
\end{proposition}
\begin{proof}
Order monomials first by their total degree in $x_{k+1},\ldots,x_n$, breaking ties lexicographically with $x_n>\cdots>x_1$.
This defines a monomial order satisfying $x_1<\cdots<x_n$.
By~\cite[Theorem~1.1]{PSW24}, the leading monomial of $F_w$ in this order is $x^{r(w)}$.
It therefore has maximal total degree in $x_{k+1},\ldots,x_n$.
Since $F_w$ is homogeneous of degree $d(w)=\sum_{i=1}^n r_i(w)$, the same monomial has minimal total degree in $x_1,\ldots,x_k$. Thus
\[
m_{[k]}(w)=d(w)-\sum_{i=k+1}^n r_i(w)=\sum_{i=1}^k r_i(w).
\]
For $J=[k]$, the operator $T_J$ sorts the tail of $w$ and leaves its first $k$ entries fixed.
Thus $T_{[k]}(w)=v_k$, and Corollary~\ref{cor:compute} gives $D_{[k]}(w)=\raj(v_k)$.
\end{proof}

\begin{proof}[Proof of the equality case in Theorem~\ref{thm:degree}]
If $w$ is dominant, then by~\eqref{eq:dominant}, $\G_w=x^{c(w)}$ and $D_J(w)=m_J(w)=c(w)(J)$ for every $J$.

If $w$ contains a $132$ pattern, let $p$ be the earliest position that begins one, and let $u$ be the standardization of $(w(p),\ldots,w(n))$, obtained by replacing its entries by their ranks.

For the one-step factorization, let $z\in S_m$ with $m\geq2$ have no $132$ pattern starting at position $1$. Put $a=z(1)$ and let $v$ be the standardization of $(z(2),\ldots,z(m))$.
The values greater than $a$ occur in increasing order in $z$, since a decreasing pair of them would form a $132$ pattern with $a$.
Thus the values $a,\ldots,m-1$ occur in increasing order in $v$, so $\ell(s_iv)>\ell(v)$ for $a\leq i\leq m-2$.
By~\cite[Theorem~5.8 and (5.2)]{LRS06}, the operators $\phi_i$ in this range annihilate $\G_v$ and commute with multiplication by the first variable $x_1$.
The factors $1+x_1\phi_i$ in the Lascoux--Sch\"utzenberger branching formula~\cite[Theorem~2.5]{LS82} therefore fix $x_1^{a-1}\G_v(x_2,\ldots,x_m)$, giving
\[
\G_z(x_1,\ldots,x_m)=x_1^{a-1}\G_v(x_2,\ldots,x_m).
\]
Standardization preserves the relative order of the remaining entries, so we can repeat this step for positions $1,\ldots,p-1$.
At position $i$, the exponent contributed is $c_i(w)$, the number of smaller entries to its right.
Hence
\begin{equation}\label{eq:fixed-rows}
\G_w(x)=\left(\prod_{i=1}^{p-1} x_i^{c_i(w)}\right)\G_u(x_p,\ldots,x_n),
\end{equation}
where the product is empty when $p=1$.

By~\eqref{eq:fixed-rows}, the first $p-1$ exponents are fixed at $c_i(w)$ throughout the support. The remaining exponents come from $\G_u$, and the top homogeneous component of $\G_w$ is the same monomial factor times $\G_u^{\topdeg}$.
For every $j<p$, both quantities for $J=\{j\}$ equal $c_j(w)$ and both quantities for $J=[j]$ equal $\sum_{i\leq j}c_i(w)$, since $\G_u(\one)=1$.
The fixed monomial factor in~\eqref{eq:fixed-rows} gives
\[
D_{[p]}(w)=\sum_{i<p} c_i(w)+D_{\{p\}}(w),\qquad
m_{[p]}(w)=\sum_{i<p} c_i(w)+m_{\{p\}}(w).
\]
Subtracting the first equality from the second shows that the prefix and singleton gaps agree.
Propositions~\ref{prop:singleton} and~\ref{prop:prefix} give $D_{\{p\}}(w)=D_{\{1\}}(u)=c_1(u)$ and $m_{\{p\}}(w)=m_{\{1\}}(u)=r_1(u)$.
Standardization preserves these code entries, giving $c_1(u)=c_p(w)$ and $r_1(u)=r_p(w)$.
By~\cite[Proposition~3.2]{PSW24}, $r_p(w)>c_p(w)$ because $p$ starts a $132$ pattern.
Thus the inequalities for the singleton and the prefix first become strict at $p$, with
\begin{equation}\label{eq:first-pattern-gap}
m_{\{p\}}(w)-D_{\{p\}}(w)=m_{[p]}(w)-D_{[p]}(w)=r_p(w)-c_p(w)>0.
\end{equation}
In particular, equality for every $J$ forces $w$ to avoid $132$.
\end{proof}

\section{An open question on coefficient sums}
Corollary~\ref{cor:enlarged} gives a sufficient condition for a box to have coefficient sum $1$.
To ask which boxes have this property for a given $w\in S_n$, let
\[
\mathcal U_w=\{\beta\in\nneg:\Lambda_\beta(\G_w)=1\}.
\]

\begin{example}\label{ex:outside-region}
For $w=13524$, only $x_1,x_2,x_3$ occur.
Let $e_1,e_2,e_3$ be the elementary symmetric polynomials in these three variables.
The recurrence~\eqref{eq:recurrence} gives
\[
\G_{13524}=e_1e_2-e_3-e_2^2-e_1e_3+2e_2e_3-e_3^2.
\]
Its highest-degree component is $-e_3^2=-x_1^2x_2^2x_3^2$.
Take $\beta=(0,1,2,0,0)$.
Since $\beta_1=0$, only terms independent of $x_1$ can lie in the box.
Setting $x_1=0$ gives
\[
\G_{13524}(0,x_2,x_3,1,1)=x_2x_3^2+x_2^2x_3-x_2^2x_3^2.
\]
Of these three terms, only $x_2x_3^2$ lies in the box.
Its coefficient is $1$, so $\beta\in\mathcal U_{13524}$.
On the other hand,
\[
D_{\{1,2,3\}}(13524)=6
>\beta(\{1,2,3\})+3-1=5.
\]
Thus $\beta$ lies outside the subset given by~\eqref{eq:enlarged-region}.
\end{example}

Example~\ref{ex:outside-region} leads to the following question. What combinatorial criterion on $w$ and $\beta$ determines whether $\beta\in\mathcal U_w$?

For a multiplicity-free Schubert polynomial $\mathfrak S_w$, the M\"obius inversion formula of Pechenik and Satriano~\cite[Theorem~1]{PS24} gives the full set.
Let $b_w$ count the cells in each row of the upper closure of the Rothe diagram, obtained by filling the cells above each Rothe diagram cell in its column.
The poset in that formula consists of the vectors at most $b_w$ that dominate some exponent in $\supp(\G_w)$, with a minimum $\hat 0$ adjoined.
As all exponents of $\G_w$ are at most $b_w$~\cite[Theorem~1.2]{MSS22}, replacing $\beta$ by its coordinatewise minimum with $b_w$ leaves the sum unchanged.
If the truncated vector belongs to the poset, the M\"obius recurrence gives a sum of $1$. Otherwise its box contains no support exponents and the sum is $0$.
By~\eqref{eq:pipe-single}, each exponent in $\supp(\G_w)$ is the weight of a pipe dream for $w$.
Keeping only the steps of its reading word that increase the permutation length gives a reduced pipe dream for the same $w$, whose weight is coordinatewise at most the original weight.
The reduced pipe dreams give the monomials of $\mathfrak S_w$~\cite{BB93}, so in this case
\[
\mathcal U_w=\{\beta\in\nneg:\alpha\leq\beta\text{ for some }\alpha\in\supp(\mathfrak S_w)\}.
\]

\section*{Acknowledgements}
\begingroup
\raggedright
This work was supported by the Natural Science Foundation of Tianjin City \mbox{(Grant No.~25JCQNJC00250)} and the National Natural Science Foundation of China \mbox{(Grant No.~12001398)}.
\par
\endgroup

\section*{AI declaration}
ChatGPT (OpenAI) helped us check the mathematical arguments for correctness and assisted with manuscript writing. We reviewed its output and take full responsibility for the published article.

\end{document}